\documentclass[runningheads]{llncs}

\usepackage[T1]{fontenc}
\usepackage{amsmath,amssymb,amsfonts}
\usepackage{graphicx}
\usepackage{subfigure}
\usepackage{booktabs}
\usepackage{algorithm}
\usepackage{algpseudocode}
\usepackage{hyperref}
\usepackage[per-mode=repeated-symbol]{siunitx}
\usepackage{tikz}
\usetikzlibrary{arrows.meta,positioning,fit,calc}

\newcommand{\E}{\mathbb{E}}
\newcommand{\given}{\,|\,}
\newcommand{\argmin}{\operatorname*{arg\,min}}
\newcommand{\KL}{\textup{KL}}
\newcommand{\DKL}[2]{{D}_{\KL}\left(#1{\mid \mid} #2 \right)}
\newcommand{\bv}[1]{\mathbf{#1}}
\newcommand{\subscr}[2]{#1_{\textup{#2}}}
\newcommand{\np}{\subscr{n}{$\pi$}}
\newcommand{\Model}{BeFree-Gate}

\newtheorem{Remark}{Remark}
\newtheorem{Property}{Property}
\newtheorem{Assumption}{Assumption}
\newtheorem{Problem}{Problem}

\title{Policy Composition in Partially Observable Environments Under the Free Energy Principle}
\titlerunning{Policy Composition in Partially Observable Environments}

\author{Francesca Rossi\inst{1,*}\orcidID{0009-0005-5663-260X} \and
Giovanni Russo\inst{2}\orcidID{0000-0001-5001-3027}}

\authorrunning{F. Rossi \and G. Russo}
\institute{Scuola Superiore Meridionale, Naples, Italy\\
\email{f.rossi@ssmeridionale.it}\\ 
\and
University of Salerno, Fisciano, Italy\\
\email{giovarusso@unisa.it}}

\begin{document}
\maketitle

\begin{abstract}
We consider the problem of composing a set of simple policies, or primitives, to fulfill planning and control tasks in partially observable environments. To address this problem, we introduce \emph{\Model}: an extension of a recent free-energy composition framework to partially observable settings. In \Model, the agent maintains a belief over hidden states through variational filtering and combines belief-conditioned primitives via a gating mechanism that minimizes an expected free energy. The objective combines an instrumental cost, an epistemic information gain and a policy complexity, capturing task performance, information gathering, and consistency with an action prior, respectively.
After formulating and characterizing primitive composition in partially observable environments as an optimal control problem, we introduce an algorithm to address the problem. We validate \Model~in a robotic key-door task. The experiments, including hardware deployments on a unicycle robot, show that \Model~allows the robot to effectively complete the task. An additional ablation study highlights the information-seeking role of the epistemic term in the objective.
\end{abstract}

\section{Introduction}
Autonomous agents often do not have access to the true state of the world. Instead, they must infer hidden causes of sensory observations and select actions that both accomplish external goals and improve future inference. This dual role of action is central to active inference, where perception and control are treated as coupled consequences of free-energy minimization~\cite{friston2010,parr2022,pezzulo2018}. 
A complementary line of work in learning and control studies modularity and compositionality~\cite{sutton1998,garrabe2023,TJP-SPW:23}. Rather than using a single monolithic policy, an agent may be endowed with a library of simpler policies or motor primitives and then solve the higher-level problem of composing them. This approach is attractive in, e.g., robotics because simple primitives can be reusable and interpretable and enable more efficient adaptation across tasks. 
Modular architectures in the literature include mixture-of-experts, MOSAIC, motor-primitives approaches and hierarchical reinforcement learning~\cite{DMW-MK:98,RAJ-MIJ-SJN-GEH:91,RSS-DP-SS:99,SP-BS-AT-CQ:21,AP-CD-JP-GN:18}. In these architectures, complex behavior is obtained by selecting, weighting, or sequencing simpler modules, illustrating the usefulness of modular control. 

This motivates the study of primitive composition in settings where the agent has to make decisions under uncertainty. In such settings, the relevant information state is no longer the true state but a belief over hidden states, as in belief-space planning for {Partially Observable Markov Decision Processes} (POMDPs) and probabilistic robotics~\cite{kaelbling1998,thrun2005}.
This belief-based perspective is also aligned with active inference, where actions are selected to achieve preferred outcomes while reducing uncertainty through epistemic information
gain~\cite{friston2010,parr2022,KF-FR-DO-CM-TF-GP:15,KF-TF-FR-PS-GP:17,pezzulo2018}.
Active inference and free-energy-based methods have also been increasingly explored in robotics, including, e.g., state estimation and body perception, adaptive robot control, reactive planning, robust robot navigation under model ambiguity and learning-based robust control~\cite{LDC-PL-NS-KF-SK:22,PL-CM-CP-AAM-MB-WO-AT-BM-MW-CB-JT:21,CP-RF-CHC:20,PL-GC:18,garrabe2025,AS-HJ-KF-GR:26,HJ-GR-AS-FAD:26}. The minimization of free-energy functionals also naturally arises in, e.g., Kullback-Leibler control, probabilistic design and control-as-inference~\cite{MK:96,ET:09,ET_ET:12,BK_VG_MO:13,DG-GR:22}. In this context, Free-Gate~\cite{FR-EG-GR:25} is a recent free-energy-based framework for planning and control through policy composition. In Free-Gate, a set of control primitives is linearly combined by a gating mechanism that minimizes a variational-free-energy functional. The formulation in~\cite{FR-EG-GR:25} assumes that the gating mechanism has access to the true state of the environment and composes primitives conditioned on that state. This setup is natural for fully observed environments.
A different fully observed formulation is studied in~\cite{FR-VC-FB-GR:25}.
In~\cite{FR-VC-FB-GR:25}, the problem features an entropic regularizer that makes it possible to find the optimal composition weights via a continuous-time dynamical system admitting a neural implementation.

\paragraph{\textbf{Contributions.}}
We introduce \Model, an extension of Free-Gate to partially observable settings. In \Model, the agent maintains a belief over hidden states, updates this belief using a variational filtering step, and computes the weights to compose the primitives by minimizing an expected-free-energy objective. The mixture weights are the decision variables of the gating problem, while the primitives are given and encode simple behaviors. 
The key technical contributions of this paper are as follows:
\begin{itemize}
    \item we formulate \Model, a belief-conditioned extension of Free-Gate for policy composition under partial observability. We define an expected-free-energy objective that contains an instrumental state-action cost, an epistemic information gain, and a policy complexity term. This formulation yields a belief-conditioned gating mechanism;
    \item we characterize the underlying optimization. Inspired by the rich literature on fully observable settings (see above) the problem can be  tackled via recursive arguments that involve convex optimization problems. 
    \item we turn the results into an algorithm and deploy it on an experimental testbed. We evaluate \Model~on a key-door control task, showing that the robot can successfully complete the task by composing primitives. The experiments are conducted both in simulation and on Robotarium hardware~\cite{SW-PG-LW-SM-GN-MM-ME:20}. The hardware deployment further illustrates the practical applicability of \Model. To complement the evaluation, we perform an ablation study to test the effect of the epistemic term in the objective.
\end{itemize}

The remainder of the paper is organized as follows. 
After giving the background in Section~\ref{sec:background}, we construct (Section~\ref{sec:policy_composition}) the \Model~expected-free-energy objective for belief-conditioned primitive composition and we present an algorithm to tackle the primitive composition problem.
Section~\ref{sec:validation} presents the experimental validation with an ablation study. Section~\ref{sec:conclusion}
concludes the paper.

\section{Background}
\label{sec:background}

\paragraph{\textbf{Notation.}}

Sets are denoted in calligraphic, e.g., $\mathcal{X}$, and vectors in bold, e.g., $\bv{x}$. A random variable is denoted by $\bv{V}$ and its realization by $\bv{v}$. For continuous or discrete random variables we denote the probability density function (pdf), or probability mass function, of $\bv{V}$ by $p(\bv{v})$. The support of a function $p(\cdot)$ is $\mathcal{S}(p)$. The expectation of a function $h(\cdot)$ of a continuous random variable $\bv{V}$ with pdf $p(\bv{v})$ is $\E_p[\mathbf{h}(\bv{V})]:=\int_{\mathcal{S}(p)}\mathbf{h}(\bv{v})p(\bv{v})\,d\bv{v}$.
We use the Kullback--Leibler divergence $\DKL{p}{q}:=\int_{\mathcal{S}(p)}p(\bv{v})\ln\left(\frac{p(\bv{v})}{q(\bv{v})}\right)d\bv{v}$.
The quantity $\DKL{p}{q}$ is finite only if $\mathcal{S}(p)\subset\mathcal{S}(q)$, i.e., $p$ is absolutely continuous with respect to $q$. We use the standard convention $0\log(0)=0$. For discrete variables, integrals are replaced by sums. 
Countable sets are denoted by $\lbrace w_k \rbrace_{k=k_1}^{k_n}$, where $w_k$ is the generic $k$-th element and $k_1$ and $k_n$ are the indices of the first and last element, respectively. $k_1:k_n$ is the set of consecutive integers between $k_1$ and $k_n$ (included). $\Delta^{n}:=\left\{\bv{w}\in\mathbb{R}^{n}\,\middle|\,w^{(i)}\geq 0 \ \forall i\in 1:n,\,\sum_{i=1}^{n}w^{(i)}=1\right\}$
denotes the probability simplex.

\paragraph{\textbf{Environment and Belief.}}

We consider a finite-horizon partially observable controlled Markov process. The true state at time $k$ is $\bv{x}_k\in\mathcal{X}$, the action is $\bv{u}_k\in\mathcal{U}$, and the observation is $\bv{y}_k\in\mathcal{Y}$. The true environment evolves according to
$\bv{x}_k
    \sim
    p_x(\bv{x}_k\given \bv{x}_{k-1},\bv{u}_k),
$
and generates observations according to $\bv{y}_k
    \sim
    p_y(\bv{y}_k\given \bv{x}_k)$.
The true posterior induced by the environment is
$p(\bv{x}_k\given \bv{y}_{0:k},\bv{u}_{1:k})$.
The agent in general does not have access to this distribution. Instead, the agent maintains a belief distribution $b_k\in\mathcal{B}:=\mathcal{P}(\mathcal{X})$, where $\mathcal{P}(\mathcal{X})$ is the set of probability distributions over $\mathcal{X}$.
This belief is obtained by inference under the agent's generative model. 
At step $k$, the agent has belief $b_{k-1}$ and samples an action $\bv{u}_k$ from a policy $p_u(\bv{u}_k\given b_{k-1})$, so that the environment transitions from $\bv{x}_{k-1}$ to $\bv{x}_k$; consequently, an observation $\bv{y}_k$ is generated and the belief is updated to $b_k$.

\paragraph{\textbf{Generative Model.}}

The agent is endowed with a generative model~\cite{LDC-TP-NS-SV-VN-KF:20}, that is a joint probability over states, observations and actions:
\begin{equation}
    q_{0:N}
    =
    q_0(\bv{x}_0)
    q_y(\bv y_0\given \bv x_0)
    \prod_{k=1}^{N}
    q_y(\bv{y}_k\given \bv{x}_k)
    q_x(\bv{x}_k\given \bv{x}_{k-1},\bv{u}_k)
    q_u(\bv{u}_k\given b_{k-1}),
    \label{eq:generative_model}
\end{equation}
Here, $q_0(\bv{x}_0)$ is the prior over the initial hidden state and
$q_y(\bv{y}_0\given\bv{x}_0)$ is the likelihood of the initial observation.
The model $q_y$ describes how observations are generated from hidden states, while $q_x$ describes how the agent expects hidden states to evolve under actions. The action prior $q_u$ encodes habitual, preferred, or default actions at a given belief.
The filtering posterior induced by $q_{0:N}$ is
$q(\bv{x}_k\given \bv{y}_{0:k},\bv{u}_{1:k})$.
The belief $b_k$ represents the posterior under the agent's generative model.
When inference under the agent's model is exact, $b_k(\bv{x}_k)=q(\bv{x}_k\given \bv{y}_{0:k},\bv{u}_{1:k})$;
more generally, $b_k$ may approximate this posterior.

\paragraph{\textbf{Variational Perception.}}

At each time step, perception updates the belief over hidden states. In active inference, this belief update is commonly interpreted as a variational inference step under the agent's generative model~\cite{friston2010,parr2022}. In the exact filtering case under the agent's generative model, given the previous belief $b_{k-1}$ and action $\bv{u}_k$, the agent first predicts the next hidden state:
\begin{equation}
    \tilde b_k(\bv{x}_k\given b_{k-1},\bv{u}_k)
    :=
    \int_{\mathcal X}
    q_x(\bv{x}_k\given\bv{x}_{k-1},\bv{u}_k)
    b_{k-1}(\bv{x}_{k-1})
    \,d\bv{x}_{k-1}.
    \label{eq:prediction_step}
\end{equation}
After observing $\bv{y}_k$, the posterior under the agent's generative model is
\begin{equation}
    b_k(\bv{x}_k\given b_{k-1},\bv{u}_k,\bv{y}_k)
    :=
    \frac{
        q_y(\bv{y}_k\given\bv{x}_k)
        \tilde b_k(\bv{x}_k\given b_{k-1},\bv{u}_k)
    }{
        \displaystyle
        \int_{\mathcal X}
        q_y(\bv{y}_k\given\boldsymbol{\xi})
        \tilde b_k(\boldsymbol{\xi}\given b_{k-1},\bv{u}_k)
        \,d\boldsymbol{\xi}
    }.
    \label{eq:correction_step}
\end{equation}
Equations~\eqref{eq:prediction_step}--\eqref{eq:correction_step} define the belief update operator $\tau:\mathcal{B}\times\mathcal{U}\times\mathcal{Y}\to\mathcal{B}$.
We write $b_k=\tau(b_{k-1},\bv{u}_k,\bv{y}_k)$ for the posterior belief obtained after the realized action and observation, and $b_k(\bv{x}_k)=[\tau(b_{k-1},\bv{u}_k,\bv{y}_k)](\bv{x}_k)$ for its density at $\bv{x}_k\in\mathcal X$.
We initialize the agent's belief as $b_0(\bv x_0)
=\frac{q_y(\bv y_0\given \bv x_0) q_0(\bv x_0)}{\int_{\mathcal X}q_y(\bv y_0\given \boldsymbol{\xi}) q_0(\boldsymbol{\xi}) d\boldsymbol{\xi}}$.
Equations~\eqref{eq:prediction_step}--\eqref{eq:correction_step} constitute the standard Bayesian belief update used in POMDPs and probabilistic robotics, where the belief is a sufficient statistic for planning under partial observability~\cite{kaelbling1998,thrun2005}. In active inference, the same update is interpreted as variational inference under the agent's generative model~\cite{friston2010,parr2022,LDC-TP-NS-SV-VN-KF:20}.
For nonlinear or continuous systems, $\tau$ can be approximated using an extended Kalman filter, an unscented Kalman filter, a particle filter, an amortized variational encoder, or another tractable variational-inference scheme~\cite{thrun2005,mazzaglia2022deep}.
\paragraph{\textbf{Predictive Distributions.}}

Given $b_{k-1}$, under the agent's generative transition model, the action-conditioned predictive state distribution is
the one in~\eqref{eq:prediction_step}.
The policy and the observation model then induce the predictive joint distribution
\begin{equation}
\begin{aligned}
    \rho_k(\bv{x}_k,\bv{y}_k,\bv{u}_k
    \given b_{k-1})
    :=
    &\,
    q_y(\bv{y}_k\given \bv{x}_k)
    \tilde b_k(\bv{x}_k\given b_{k-1},\bv{u}_k)
    p_u(\bv{u}_k\given b_{k-1})
        .
\end{aligned}
\label{eq:predictive_joint}
\end{equation}
The predictive joint distribution in~\eqref{eq:predictive_joint} induces the following distributions:
\begin{align*}
    \rho_k(\bv{x}_k,\bv{u}_k\given b_{k-1})
    &=
    \tilde b_k(\bv{x}_k\given b_{k-1},\bv{u}_k)
    p_u(\bv{u}_k\given b_{k-1}),
    \\
    \rho_k(\bv{x}_k,\bv{y}_k
    \given b_{k-1},\bv{u}_k)
    &=
    q_y(\bv{y}_k\given\bv{x}_k)
    \tilde b_k(\bv{x}_k
    \given b_{k-1},\bv{u}_k)\\
    \rho_k(\bv{y}_k\given b_{k-1},\bv{u}_k)
    &=
    \int_{\mathcal X}
    q_y(\bv{y}_k\given \bv{x}_k)
    \tilde b_k(\bv{x}_k\given b_{k-1},\bv{u}_k)
    d\bv{x}_k,
    \\
    \rho_k(\bv{y}_k,\bv{u}_k\given b_{k-1})
    &=
    \rho_k(\bv{y}_k\given b_{k-1},\bv{u}_k)
    p_u(\bv{u}_k\given b_{k-1}).
\end{align*}

\section{Policy Composition under Partial Observability}
\label{sec:policy_composition}

In this section, we define the belief-conditioned primitive composition and build the expected-free-energy objective by introducing its three components.
Thus, we state the \Model~optimal control problem, we define an algorithm to tackle it and derive its properties.

\paragraph{\textbf{Primitive Composition.}}
Let $\left\{\pi^{(i)}(\bv{u}_k\given b_{k-1})\right\}_{i=1}^{n_\pi}$ be a set of belief-conditioned control primitives. These primitives encode simple behaviors, which can be hand-designed or learned. For instance, the primitive set may contain simple motor primitives such as go straight, turn left or turn right. The action policy implemented by the agent is a convex mixture of these primitives:
\begin{equation}
    p_u(\bv{u}_k\given b_{k-1})
    =
    \sum_{i=1}^{n_\pi}
    w_k^{(i)}
    \pi^{(i)}(\bv{u}_k\given b_{k-1}),
    \qquad
    \bv{w}_k\in\Delta^{n_\pi}.
    \label{eq:belief_mixture_policy}
\end{equation}
The mixture weights $\bv{w}_k$ are the decision variables of the \Model~optimization problem.
Therefore, the free-energy gating determines how strongly each primitive behavior should contribute to the optimal policy.

\paragraph{\textbf{Instrumental Value.}}
The instrumental component encodes task preferences. In active-inference formulations, preferences are often specified over observations; however, for robotics and control tasks it is also natural to define preferences over latent or physical states, e.g., goal regions, collision states, or unsafe parts of the workspace. Because the state is not directly observed, such costs enter the objective through their expectation under the predictive belief. Let $c_k^x:\mathcal{X}\to\mathbb{R}$ be a state cost and $c_k^u:\mathcal{U}\to\mathbb{R}$ be an action cost. The instrumental value of a primitive mixture is
\begin{equation}
    \mathcal{I}_k(\bv{w}_k,b_{k-1})
    :=
    \E_{\rho_k(\bv{x}_k,\bv{u}_k\given b_{k-1})}
    \left[
    c_k^x(\bv{X}_k)+c_k^u(\bv{U}_k)
    \right].
    \label{eq:instrumental_value}
\end{equation}
This term is the belief-space analogue of the expected state-action cost used in Free-Gate.
This is consistent with formulations of expected free energy in terms of state control and with recent discussions of risk over states and internal-state preferences~\cite{mazzaglia2022deep,champion2026reframing}. 
If preferences are instead specified over observations, an observation cost $c_k^y(\bv{y}_k)$ can be used analogously by taking expectation with respect to the predictive observation distribution.

\paragraph{\textbf{Epistemic Value.}}

The epistemic component rewards actions expected to reduce uncertainty about hidden states.
Before observing $\bv{y}_k$, the predictive belief over $\bv{x}_k$ under action $\bv{u}_k$ is $\tilde b_k(\bv{x}_k\given b_{k-1},\bv{u}_k)$. 
The posterior under the agent's generative model is $b_k(\bv{x}_k\given b_{k-1},\bv{u}_k,\bv{y}_k)$.
Given $b_{k-1}$ and for any $\bv{u}_k$, we define the information gain
\begin{equation}
    \mathsf{I}(\bv{X}_k;\bv{Y}_k
    \given b_{k-1},\bv{U}_k=\bv{u}_k):=
    \E_{\rho_k(\bv{x}_k,\bv{y}_k
    \given b_{k-1},\bv{u}_k)}
    \left[
    \log
    \frac{
        b_k(\bv{x}_k\given b_{k-1},\bv{u}_k,\bv{y}_k)
    }{
        \tilde b_k(\bv{x}_k\given
        b_{k-1},\bv{u}_k)
    }
    \right].
\label{eq:conditional_information_gain}
\end{equation}
Then the expected information gain is
\begin{align}
    \mathcal{E}_k(\bv{w}_k,b_{k-1})
    &:={}
    \E_{p_u(\bv{u}_k\given b_{k-1})}
    \left[
    \mathsf{I}(\bv{X}_k;\bv{Y}_k
    \given b_{k-1},\bv{U}_k=\bv{u}_k)
    \right]
    \label{eq:epistemic_value}
    \\
    &={}
    \E_{\rho_k(\bv{y}_k,\bv{u}_k\given b_{k-1})}
    \left[
    \DKL{
    b_k(\cdot\given b_{k-1},\bv{u}_k,\bv{y}_k)}{
    \tilde b_k(\cdot\given b_{k-1},\bv{u}_k)}
    \right].
    \nonumber
\end{align}
Large values of $\mathcal{E}_k$ correspond to actions expected to make the posterior belief differ substantially from the predictive belief. Thus, maximizing $\mathcal{E}_k$ promotes epistemic actions.
This epistemic term is also called epistemic value or Bayesian surprise in active inference~\cite{KF-FR-DO-CM-TF-GP:15,KF-TF-FR-PS-GP:17,parr2022}.

Equivalently, expected information gain can be written as expected uncertainty reduction:
\begin{equation}
\label{eq:uncertainty_reduction}
\begin{aligned}
    \mathcal{E}_k(\bv{w}_k,b_{k-1})
    =
    \E_{p_u(\bv{u}_k\given b_{k-1})}
    \Big[
    &
    \mathcal{H}[\tilde b_k(\cdot\given b_{k-1},\bv{u}_k)]
    \nonumber\\
    &\!\!
    -\E_{\rho_k(\bv{y}_k\given b_{k-1},\bv{u}_k)}
    \left[
    \mathcal H[
    b_k(\cdot\given b_{k-1},\bv{u}_k,\bv{y}_k)]
    \right]
    \Big].
\end{aligned}
\end{equation}
This expression shows explicitly that epistemic value favors actions expected to reduce posterior uncertainty.

\paragraph{\textbf{Policy Complexity.}}

The policy-complexity term penalizes deviations of the composed policy from the action prior $q_u(\bv{u}_k\given b_{k-1})$:
\begin{equation}
    \mathcal{C}_k(\bv{w}_k,b_{k-1})
    :=
    \DKL{
    p_u(\cdot\given b_{k-1})
    }{
    q_u(\cdot\given b_{k-1})
    }.
    \label{eq:policy_complexity}
\end{equation}
This term regularizes the primitive mixture. It discourages unnecessary deviations from habitual, preferred, or default actions encoded by the generative model. In \Model, this term is also the mechanism that connects expected-free-energy minimization with policy composition: the gate searches for a posterior action distribution, constrained to be a mixture of primitives, that remains close to the action prior unless instrumental or epistemic considerations justify a deviation.

\paragraph{\textbf{Expected-Free-Energy Objective.}}

Combining the instrumental, epistemic, and policy-complexity terms, the \Model~stage objective is
\begin{equation}
    G_k(\bv{w}_k,b_{k-1})
    :=
    \mathcal{I}_k(\bv{w}_k,b_{k-1})
    -
    \mathcal{E}_k(\bv{w}_k,b_{k-1})
    +
    \mathcal{C}_k(\bv{w}_k,b_{k-1}),
    \label{eq:one_step_efe}
\end{equation}
where we emphasized the dependence of all terms on the weights $\bv{w}_k$ due to the choice of the policy according to~\eqref{eq:belief_mixture_policy}.
The instrumental term favors low-cost predicted states and actions, the negative epistemic term favors actions expected to reduce uncertainty, and the policy-complexity term penalizes deviations of the composed policy from the action prior.
Equivalently, using the definitions above,
\begin{align*}
    G_k(\bv{w}_k,b_{k-1})
    =
    &
    \E_{\rho_k(\bv{x}_k,\bv{u}_k\given b_{k-1})}
    \left[
    c_k^x(\bv{X}_k)+c_k^u(\bv{U}_k)
    \right]
    \\
    &-
    \E_{\rho_k(\bv{y}_k,\bv{u}_k\given b_{k-1})}
    \left[
    \DKL{
    b_k(\cdot\given b_{k-1},\bv{u}_k,\bv{y}_k)}{\tilde b_k(\cdot\given b_{k-1},\bv{u}_k)}
    \right]
    \\
    &+
    \DKL{
    p_u(\cdot\given b_{k-1})
    }{
    q_u(\cdot\given b_{k-1})
    }.
\end{align*}

\subsection{\Model: Problem Statement}

We can now state the \Model~optimal control problem.

\begin{Problem}[\Model]\label{prob:befree_gate}
Given the agent generative model $(q_0,q_x,q_y,q_u)$, the initial observation $\bv{y}_0$, the state and action
costs $c_k^x$ and $c_k^u$, and the belief-conditioned primitives
$\{\pi^{(i)}(\bv{u}_k\given b_{k-1})\}_{i=1}^{n_\pi}$, find the sequence
of gating weights $\{\bv{w}_k^\star\}_{k=1}^{N}$ such that
\begin{align}
    \{\bv{w}_k^\star\}_{k=1}^{N}
    \in
    \argmin_{\{\bv{w}_k\}_{k=1}^{N}}
    \quad
    &
    \E_{\rho_{1:N}}\left[
    \sum_{k=1}^{N}
    G_k(\bv{w}_k,b_{k-1})
    \right]
    \label{eq:befree_gate_problem_compact}
    \\
    \mathrm{s.t.}
    \quad
    &
    p_u(\bv{u}_k\given b_{k-1})
    =
    \sum_{i=1}^{n_\pi}
    w_k^{(i)}
    \pi^{(i)}(\bv{u}_k\given b_{k-1}),
    \nonumber\\
    &
    \bv{w}_k\in\Delta^{n_\pi},
    \nonumber\\
    &
    b_k=\tau(b_{k-1},\bv u_k,\bv y_k),
    \qquad
    \forall k\in \{1,\dots,N\}.
    \nonumber
\end{align}
\end{Problem}

Here, $\rho_{1:N}$ denotes the trajectory distribution induced by the agent's generative model, the composed policy, and the belief update:
\[
\rho_{1:N}
=
b_0(\bv{x}_0)
\prod_{k=1}^{N}
q_y(\bv{y}_k\given \bv{x}_k)
q_x(\bv{x}_k\given \bv{x}_{k-1},\bv{u}_k)
p_u(\bv{u}_k\given b_{k-1})
.
\]
The distribution $\rho_{1:N}$, conditioned on $\bv y_0$, starts from $b_0$ and differs from the prior generative model $q_{0:N}$ in~\eqref{eq:generative_model} 
in the action factor: the prior action model $q_u$ is replaced by the policy $p_u(\bv{u}_k\given b_{k-1})$.

The gate defines a decision rule mapping the current belief to the optimal weights.
Note that the agent is not assumed to know the true environment transition $p_x$. Instead, \Model~plans and updates beliefs under the agent's internal generative model $q_x,q_y$.
When the model is exact, $q_x=p_x$ and $q_y=p_y$.

The optimal composed policy is $p_u^\star(\bv{u}_k\given b_{k-1})=\sum_{i=1}^{n_\pi}w_k^{(i),\star}\pi^{(i)}(\bv{u}_k\given b_{k-1})$ for $k=1:N$, with $w_k^{(i),\star}$ being the $i$-th element of $\bv{w}_k^\star$.
\begin{Remark}
In the fully observed case, the belief collapses to a Dirac distribution
centered at the observed state, i.e.,
$b_{k-1}(\bv{x})=\delta(\bv{x}-\bv{x}_{k-1})$. In this case, belief-conditioned primitives reduce to state-conditioned primitives,
$\pi^{(i)}(\bv{u}_k\given b_{k-1})
=
\pi^{(i)}(\bv{u}_k\given \bv{x}_{k-1})$, and \Model~recovers the structure of Free-Gate~\cite{FR-EG-GR:25}.
\end{Remark}

\paragraph{\textbf{Algorithm.}}

Algorithm~\ref{alg:befree_gate_exact} summarizes the finite-horizon recursion used to tackle Problem~\ref{prob:befree_gate}. This recursion derives from the dynamic-decomposition property~\ref{prop:dyn_decomp} stated below. In the algorithm, $V_k$ denotes the optimal cost-to-go from step $k$, with terminal condition $V_{N+1}(b_N)=0$, and $J_k(\bv{w}_k,b_{k-1})$ is the one-step objective augmented with the expected cost-to-go.
As in standard POMDP and active-inference planning, computing the value functional exactly over the belief space is generally intractable for continuous or large discrete systems~\cite{kaelbling1998,thrun2005,paul2024}. 
In practical implementations, one may use receding-horizon planning or approximate value functions, as we do in the validation section.
In Fig.~\ref{fig:flow_diagram} (Appendix~\ref{appendix_figures}) we show a computational-flow diagram of one step of the algorithm.

\begin{algorithm}[t]
\caption{\Model}
\label{alg:befree_gate_exact}
\begin{algorithmic}[1]
\State \textbf{Input:} Horizon $N$; generative model $q_0,q_x,q_y,q_u$; initial observation $\bv{y}_0$; costs $c_k^x,c_k^u$; primitives $\{\pi^{(i)}\}_{i=1}^{n_\pi}$.
\State \textbf{Output:} $\{p_u^\star(\bv{u}_k\given b_{k-1})\}_{k=1}^{N}$.
\State Initialize
$b_0(\bv x_0)
\gets
\frac{q_y(\bv y_0\given\bv x_0) q_0(\bv x_0)
}{\int_{\mathcal X}
q_y(\bv y_0\given\boldsymbol\xi) 
q_0(\boldsymbol\xi) d\boldsymbol\xi
}$.
\State Set $V_{N+1}(\cdot)\gets 0$.
\For{$k=N,N-1,\ldots,1$}
    \For{each belief $b_{k-1}$}
        \State 
        $
        J_k(\bv{w}_k,b_{k-1})
        \gets
        G_k(\bv{w}_k,b_{k-1})
        +
        \E_{\rho_k(\bv{y}_k,\bv{u}_k\given b_{k-1})}
        \left[
        V_{k+1}\!\left(\tau(b_{k-1},\bv{u}_k,\bv{y}_k)\right)
        \right],$
        \Statex \hspace{\algorithmicindent}
        where $\tau$ is defined by~\eqref{eq:prediction_step}--\eqref{eq:correction_step}.
        \State Compute
        $\bv{w}_k^\star
        \in
        \argmin_{\bv{w}_k\in\Delta^{n_\pi}}
        J_k(\bv{w}_k,b_{k-1}).
        $
        \State Set
        $
        V_k(b_{k-1})
        \gets
        J_k(\bv{w}_k^\star,b_{k-1}).
        $
        \State Set
        $
        p_u^\star(\bv{u}_k\given b_{k-1})
        \gets
        \sum_{i=1}^{n_\pi}
        w_k^{(i),\star}
        \pi^{(i)}(\bv{u}_k\given b_{k-1}).
        $
    \EndFor
\EndFor
\end{algorithmic}
\end{algorithm}

\subsection{Properties of \Model}

We now state two key properties of \Model, which can be derived following established
arguments for the fully observable case (see, e.g., references in the introduction). The first property shows that the finite-horizon problem can be solved via a
backward recursion over beliefs, where each step is a one-step gating problem. The second property shows that each
fixed-belief one-step problem is convex in the primitive weights. The proofs, which follow derivations closely related to the ones for the fully observable setting, are in Appendix~\ref{appendix_proofs}.
\begin{Assumption}\label{ass:primitive_regular}
The primitives are bounded and have full support on $\mathcal{U}$.
\end{Assumption}

\begin{Assumption}\label{ass:prior_support}
The action prior $q_u(\bv{u}_k\given b_{k-1})$ has full support on $\mathcal{U}$.
\end{Assumption}

Let $\bv{w}:=(\bv{w}_1,\ldots,\bv{w}_N)$ and let
$F(\bv{w})$ denote the cost functional in
Problem~\ref{prob:befree_gate}. We make the following standing assumption.

\begin{Assumption}\label{ass:finiteness}
The feasible set $\mathcal{W}
:=
\left\{
\bv{w}
\,\middle|\,
\bv{w}_k\in\Delta^{n_\pi}\ \forall k,\ 
\
F(\bv{w})<+\infty
\right\}
$
is nonempty.
\end{Assumption}

\begin{Assumption}\label{ass:affine_independence}
For every $k \in \{1,\dots,N\}$ and every $b_{k-1} \in \mathcal{B}$, the primitives $\{\pi^{(i)}(\cdot \given b_{k-1})\}_{i=1}^{n_\pi}$ are affinely independent on $\mathcal{U}$. That is, if there exists a vector $\bv{a} \in \mathbb{R}^{n_\pi}$ such that 
$\sum_{i=1}^{n_\pi} a^{(i)} \pi^{(i)}(\bv{u}_k \given b_{k-1}) = 0$ for a.e. $\bv{u}_k \in \mathcal{U}$ and $\sum_{i=1}^{n_\pi} a^{(i)} = 0$,
then $a^{(i)} = 0$ for all $i \in \{1,\dots,n_\pi\}$.
\end{Assumption}

\begin{Remark}\label{rem:assumptions}
Assumption~\ref{ass:primitive_regular} is a mild regularity condition ensuring that the primitive mixtures are well-defined densities; it is automatically satisfied in, e.g., the finite action-space case.  Assumption~\ref{ass:prior_support} guarantees that the policy-complexity term in~\eqref{eq:policy_complexity} is well defined, since the composed policy is absolutely continuous with respect to the action prior. 
Assumption~\ref{ass:finiteness} rules out degenerate cases in which the objective is infinite on the feasible set. 
Finally, Assumption~\ref{ass:affine_independence} is only needed for the strict-convexity statement in Property~\ref{prop:convexity} and it ensures that distinct weight vectors induce distinct composed policies. 
\end{Remark}

\begin{Property}[Dynamic decomposition]
\label{prop:dyn_decomp}
Solving the finite-horizon Problem~\ref{prob:befree_gate} is equivalent to solving a sequence of one-step problems backwards in time. In particular, given the current belief $b_{k-1}$, the optimal weights at step $k$ are
\begin{equation}
\label{eq:one_step_befree_gate_problem}
\begin{aligned}
    \bv{w}_k^\star
    \in
    \argmin_{\bv{w}_k\in\Delta^{n_\pi}}
    & G_k(\bv{w}_k,b_{k-1})
    +\E_{\rho_k(\bv{y}_k,\bv{u}_k\given b_{k-1})}
    \left[
    V_{k+1}\!\left(
    \tau(b_{k-1},\bv{u}_k,\bv{y}_k)\right)
    \right]
    \\
    \mathrm{s.t.}
    \quad
    &
    p_u(\bv{u}_k\given b_{k-1})
    =
    \sum_{i=1}^{n_\pi}
    w_k^{(i)}
    \pi^{(i)}(\bv{u}_k\given b_{k-1}),
\end{aligned}
\end{equation}
where $V$ is the cost-to-go, defined as
\begin{equation*}
    V_k(b_{k-1})
    =
    \min_{\bv{w}_k\in\Delta^{n_\pi}}
    G_k(\bv{w}_k,b_{k-1})
    +\E_{\rho_k(\bv{y}_k,\bv{u}_k\given b_{k-1})}
    \left[
    V_{k+1}\!\left(
    \tau(b_{k-1},\bv{u}_k,\bv{y}_k)\right)
    \right],
\end{equation*}
for all $k\in \{1,\dots,N\}$ and with $V_{N+1}(b_N)=0$.
\end{Property}
\noindent
For compactness, we denote the objective in~\eqref{eq:one_step_befree_gate_problem} as $J_k(\bv{w}_k,b_{k-1})
    {:=}
    G_k(\bv{w}_k,b_{k-1})+
    \E_{\rho_k(\bv{y}_k,\bv{u}_k\given b_{k-1})}
    \left[
    V_{k+1}\!\left(
    \tau(b_{k-1},\bv{u}_k,\bv{y}_k)\right)
    \right]$.

\begin{Remark}
In practice, exact belief-space recursion is generally infeasible; the algorithm may use a finite-dimensional approximation or parametrization of $\mathcal{B}$.
\end{Remark}

\begin{Property}[Convexity]
\label{prop:convexity}
Given a belief $b_{k-1}$, if
Assumptions~\ref{ass:primitive_regular}--\ref{ass:finiteness} hold, the map
$\bv{w}_k\mapsto J_k(\bv{w}_k,b_{k-1})$ is convex on
$\Delta^{n_\pi}$. If, in addition, Assumption~\ref{ass:affine_independence}
holds, then $J_k(\cdot,b_{k-1})$ is strictly convex on $\Delta^{n_\pi}$. 
\end{Property}

\section{Validation}
\label{sec:validation}

\begin{figure}[b!]
\centering
    \subfigure[]{
    \includegraphics[width=0.47\textwidth]{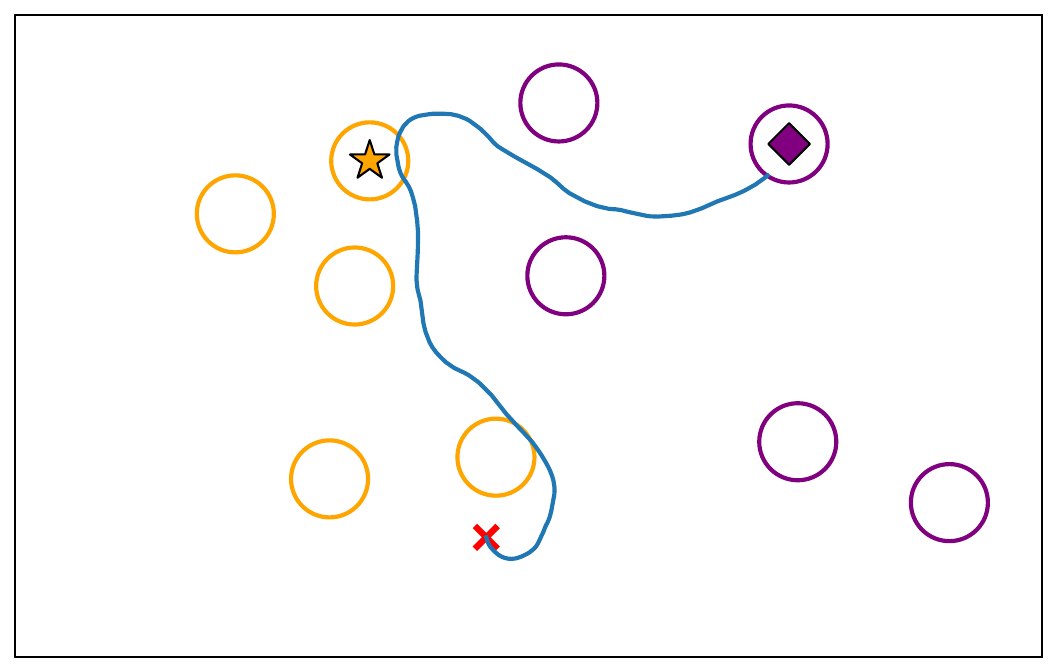}
    \label{fig:robotarium_traj_epi}}
    \subfigure[]{
    \includegraphics[width=0.47\textwidth]{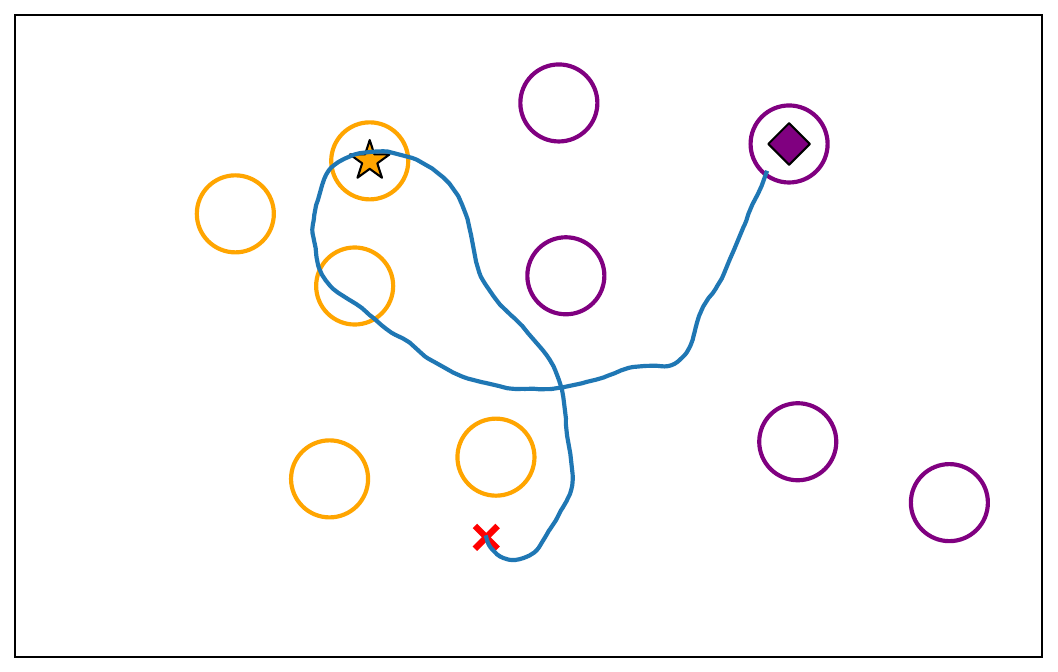}
    \label{fig:robotarium_traj_no_epi}}
    \subfigure[]{
    \includegraphics[width=0.47\textwidth]{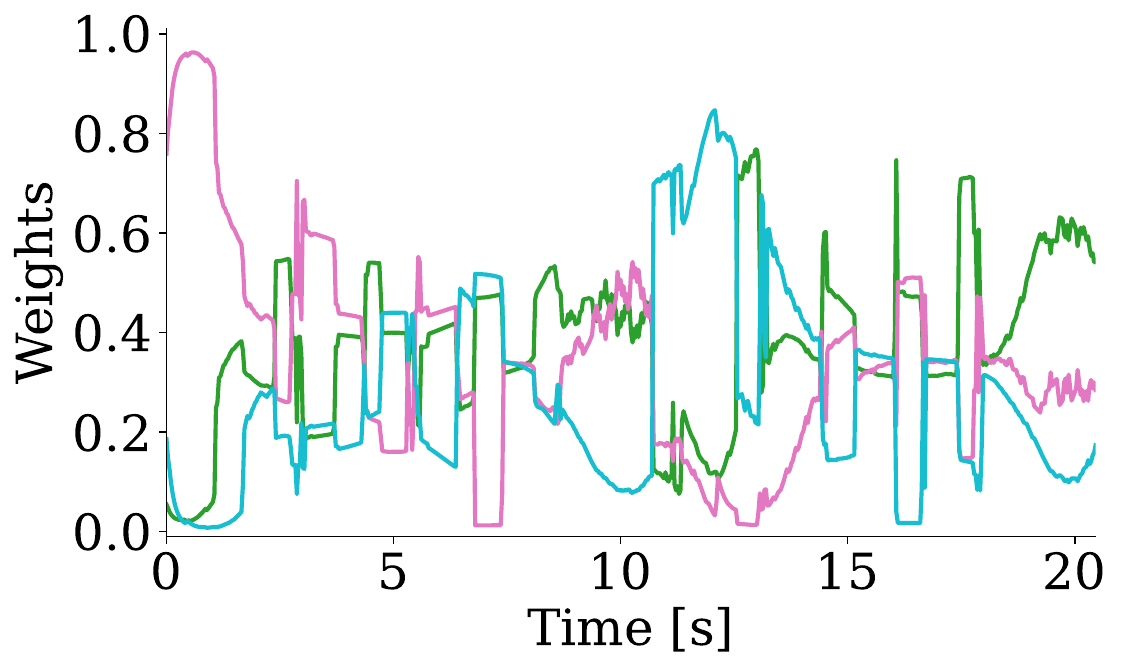}
    \label{fig:robotarium_weights_epi}}
    \subfigure[]{
    \includegraphics[width=0.47\textwidth]{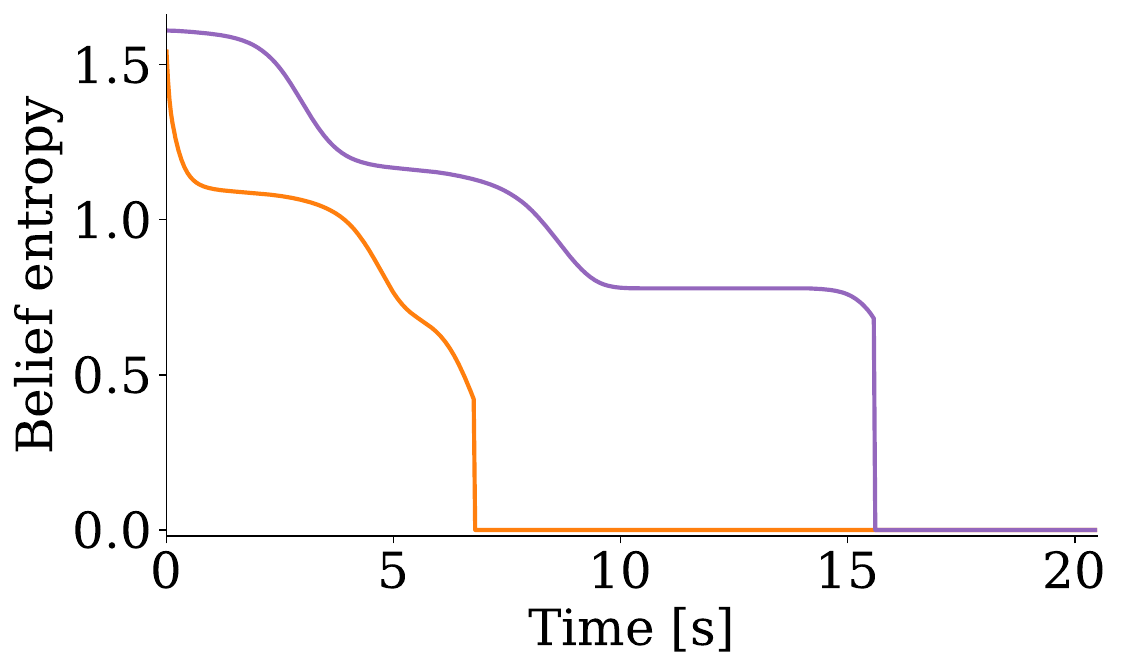}
    \label{fig:robotarium_epi_entropy}}
\caption{Representative experiments of the Robotarium key-door task.
\subref{fig:robotarium_traj_epi}--\subref{fig:robotarium_traj_no_epi} Robot trajectories (blue) generated by \Model~with (a) and without (b) the epistemic term. The red cross denotes the initial position. Orange and purple circles denote candidate key and door locations, respectively, the star is the true key, and the diamond is the true door.
\subref{fig:robotarium_weights_epi} Temporal evolution of the optimal primitive weights for the epistemic agent experiment in (a). Green corresponds to the go-straight primitive, pink to the counterclockwise-turn primitive, and cyan to the clockwise-turn primitive.
\subref{fig:robotarium_epi_entropy} Entropy of the beliefs over key (orange) and door (purple) identities for the epistemic agent experiment in (a). Decreases indicate informative observations and belief updating.
}
\label{fig:robotarium_results}
\end{figure}

We validate \Model~on a Robotarium~\cite{SW-PG-LW-SM-GN-MM-ME:20} implementation of a partially observable key-door navigation task inspired by the key-door setting used in~\cite{WWLN-ML-TVDL-BDV:26}. We also deploy the algorithm on Robotarium hardware, supporting the applicability in real-world settings.
The code and videos of the hardware experiments are available at~\href{https://github.com/francesca-rossi1/BeFree-Gate}{https://github.com/francesca-rossi1/BeFree-Gate}.

The robot pose is $\bv{s}_k=(p_{x,k},p_{y,k},\theta_k)$, with position $\bv{p}_k=(p_{x,k},p_{y,k})\in[-1.6,1.6]\times[-1,1]$ and orientation $\theta_k\in[-\pi,\pi)$. The hidden task variables are the identities of the true key and the true door among 5 respective candidates, i.e., $z_k^{\mathrm{K}}\in\{1,\ldots,5\}$ and  $z_k^{\mathrm{D}}\in\{1,\ldots,5\}$, respectively. Since the true key and door do not move, $z_k^{\mathrm{K}}=z^{\mathrm{K}}$ and $z_k^{\mathrm{D}}= z^{\mathrm{D}}$ for every $k$. The hidden state is therefore $\bv{x}_k=(\bv{s}_k,z^{\mathrm{K}},z^{\mathrm{D}},m_k)$, where $m_k\in\{0,1\}$ indicates whether the robot is carrying the key ($m_k=1$) or not ($m_k=0$). The action is the unicycle command $\bv{u}_k=(v_k,\omega_k)$, with fixed forward speed $v_k=\bar v=0.2\,\si{m/s}$ and controlled angular velocity $\omega_k\in[-3.6,3.6]\,\si{rad/s}$. In the implementation, the angular-velocity space is uniformly discretized into $37$ bins. The Robotarium time step is $dt=0.033\,\si{s}$.

The agent's generative model in~\eqref{eq:generative_model} is instantiated by a unicycle transition model, a static identity model for the key and door, a local probabilistic observation model, and a uniform action prior. In particular, $q_x$ predicts the robot pose using the unicycle dynamics $\bv{s}_{k+1}=f(\bv{s}_k,\bar v,\omega_k)$. 
The identity components of $q_x$ are static, i.e., $q_x(z_{k+1}^{\mathrm{K}}\mid z^{\mathrm{K}})=\delta(z_{k+1}^{\mathrm{K}}-z^{\mathrm{K}})$ and $q_x(z_{k+1}^{\mathrm{D}}\mid z^{\mathrm{D}})=\delta(z_{k+1}^{\mathrm{D}}-z^{\mathrm{D}})$.
The observation variable is $\bv{y}_k=(y_k^{\mathrm{K}},y_k^{\mathrm{D}})$, where $y_k^{\mathrm{K}}\in\{\varnothing,1,\ldots,5\}$ is either no key detection, denoted by $\varnothing$, or a detected key-candidate index, and $y_k^{\mathrm{D}}\in\{\varnothing,1,\ldots,5\}$ is either no door detection or a detected door-candidate index. 
The key pickup and door-access radii are $0.12\,\si{m}$. The likelihood $q_y$ in~\eqref{eq:correction_step} is distance-dependent.
For an object class $A\in\{\mathrm{K},\mathrm{D}\}$ with candidate set $\{c_1^{A},\ldots,c_5^{A}\}$, the likelihood used by the agent is
\begin{equation*}
q_y(y_k^{A}=j\mid z_k^{A}=i,\bv{p}_k)
=
\begin{cases}
\exp(-\|\bv{p}_k-c_i^A\|^2/(2 r_\mathrm{s}^2)), & j=i,\\
0, & j\neq i,\ j\in\{1,\ldots,5\},\\
1-\exp(-\|\bv{p}_k-c_i^A\|^2/(2 r_\mathrm{s}^2)), & j=\varnothing.
\end{cases}
\end{equation*}
The parameter $r_\mathrm{s}=0.3\,\si{m}$ controls the spatial decay of detection probability.
Observations are therefore partial because the robot  does not directly observe $(z^{\mathrm{K}},z^{\mathrm{D}})$; it only receives local stochastic evidence about candidate identities.
The belief $b_k$ over the full hidden state $\bv{x}_k=(\bv{s}_k,z^{\mathrm{K}},z^{\mathrm{D}},m_k)$ is
$
    b_k(\bv{x}_k)
    =
    \delta(\bv{s}_k-\hat{\bv{s}}_k)\,
    \delta(m_k-\hat m_k)\,
    b_k^{\mathrm{K}}(z^{\mathrm{K}})
    b_k^{\mathrm{D}}(z^{\mathrm{D}}),
$
where $\hat{\bv{s}}_k$ is the measured Robotarium pose, $\hat m_k$ is the known carrying state, and  $b_k^{\mathrm{K}}$ and $b_k^{\mathrm{D}}$ are categorical distributions over the five key candidates and five door candidates, respectively.
In the implementation the robot pose $\bv{s}_k$ is measured exactly at each time step, and the carrying variable $m_k$ is known exactly from the task logic, i.e., $\hat{\bv{s}}_k=\bv{s}_k$ and $\hat{m}_k=m_k$. Therefore the only uncertain components of $\bv{x}_k$ are 
the key identity $z^{\mathrm{K}}$ and the door identity $z^{\mathrm{D}}$ and the implemented
belief is just a factorized categorical belief over these two variables.
The priors over the key and door identities are initialized uniformly.
Since the key and door identities are static, the prediction step~\eqref{eq:prediction_step} leaves the categorical beliefs unchanged, i.e., $\tilde b_k^{\mathrm{K}}=b_{k-1}^{\mathrm{K}}$ and
$\tilde b_k^{\mathrm{D}}=b_{k-1}^{\mathrm{D}}$ for every $k$.
After observing $y_k^{\mathrm{K}}$ and $y_k^{\mathrm{D}}$, the correction
step~\eqref{eq:correction_step} gives
$
    b_k^{\mathrm{K}}(i)
    =
    \frac{
    q_y(y_k^{\mathrm{K}}\mid z^{\mathrm{K}}=i,\bv{p}_k)
    \tilde b_k^{\mathrm{K}}(i)
    }{
    \sum_{\ell=1}^{5}
    q_y(y_k^{\mathrm{K}}\mid z^{\mathrm{K}}=\ell,\bv{p}_k)
    \tilde b_k^{\mathrm{K}}(\ell)
    }$,
$\forall i \in \{1,\ldots,5\}$,
with analogous update for $b_k^{\mathrm{D}}$.
When the robot picks up the key, the key belief is collapsed to the corresponding candidate,
i.e., $b_k^{\mathrm{K}}(i)=1$ if $i=z^{\mathrm{K}}$ and $b_k^{\mathrm{K}}(i)=0$ otherwise.
We consider $n_\pi=3$ Gaussian primitives on the angular-velocity grid, with variance $0.01$. The primitive $\pi^{(1)}$ is centered at $0\,\si{rad/s}$ for going straight, $\pi^{(2)}$ is centered at $+3.3\,\si{rad/s}$ for turning counterclockwise, and $\pi^{(3)}$ is centered at $-3.3\,\si{rad/s}$ for turning clockwise. The action prior $q_u$ is uniform.
At each decision step, the gate minimizes the belief-conditioned expected-free-energy objective.
The instrumental term in~\eqref{eq:instrumental_value} contains the state cost
$
c_k^x
(\bv{x}_k)
=
- c_{\mathrm{t}}
\exp\!\Big(
-\frac{\|\bv{p}_k-c_{z^{A_k}}^{A_k}\|^2}{2 {\sigma_t}^2}
\Big)
+
c_{\mathrm{w}}
\bigg(
\sum_{r\in\{-1.6,1.6\}}
\!\exp
\Big(
{-}\frac{(p_{x,k}-r)^2}{2\sigma_{\mathrm w}^2}
\Big)
{+}
\sum_{r\in\{-1,1\}}
\!\exp
\Big(
{-}\frac{(p_{y,k}-r)^2}{2\sigma_{\mathrm w}^2}
\Big)
\bigg)$,
where $A_k=\mathrm K$ if $m_k=0$ and $A_k=\mathrm D$ if $m_k=1$.
We set $c_{\mathrm{t}}=4$, $\sigma_t=r_{\mathrm s}/2$, $c_{\mathrm{w}}=8$, and $\sigma_{\mathrm{w}}=0.15\,\si{m}$. The action cost $c^u_k$ is $0$. 
The epistemic term in~\eqref{eq:epistemic_value} is implemented as the expected entropy reduction of the currently relevant object identity, represented by $b_k^{A_k}$, under the same likelihood $q_y$ used for belief updates.
The cost-to-go term in~\eqref{eq:one_step_befree_gate_problem} is approximated on a coarse $16\times 10$ position grid over the workspace, with planning horizon $H=8$. At each decision step, a value map is computed from the current belief by applying \(H\) dynamic-programming updates over neighboring grid cells. In the one-step action scoring used inside the gate, we use an enlarged lookahead interval $\Delta t=20dt=0.66\,\si{s}$, so that different angular velocities produce distinguishable predicted positions on the planning grid. Each action is then scored using the value associated with its predicted next position. This provides a tractable receding-horizon approximation of the belief-space recursion; see the repository for details.
Episodes terminate when the robot reaches the true door while carrying the key. The optimization problem is solved with CVXPY~\cite{SD-SB:16} using the SCS solver. The key-candidate positions, the door-candidate positions, the true key and door identities and the initial robot pose are randomized at each episode. We compare the full \Model~agent with an ablation in which the epistemic term is removed from the objective, while all the other configurations are fixed.
Representative resulting trajectories are shown in Fig.~\ref{fig:robotarium_results}\subref{fig:robotarium_traj_epi}--\subref{fig:robotarium_traj_no_epi}. The optimal primitive weights corresponding to the full \Model~experiment are shown in Fig.~\ref{fig:robotarium_results}\subref{fig:robotarium_weights_epi}, together with the entropy of the beliefs over the key and door identities in Fig.~\ref{fig:robotarium_results}\subref{fig:robotarium_epi_entropy}.
Table~\ref{tab:robotarium_results} reports aggregated results over $50$ randomized episodes. The epistemic agent picks up the key and accesses the door earlier on average.
We assessed statistical significance using paired Wilcoxon signed-rank tests~\cite{FW:45} on the per-episode results. The improvement is statistically significant for both key pickup ($p=9.93\times 10^{-5}$) and door access ($p=1.95\times 10^{-4}$).
These results suggest that expected information gain helps the gate select primitive mixtures that are more information-seeking, thereby improving task progress and reducing task-completion time.
See the repository for additional implementation details and hardware videos corresponding to the experiments in Fig.~\ref{fig:robotarium_results}.

\begin{table}[t]
\centering
\caption{Aggregated metrics, in steps, for the key-door task with and without the epistemic term in \Model. Mean and std over $50$ randomized episodes are reported.}
\label{tab:robotarium_results}
\setlength{\tabcolsep}{5pt}
\renewcommand{\arraystretch}{.8}
\begin{tabular}{lcc}
\toprule
\textbf{Model} & \textbf{Key pickup} & \textbf{Door access}\\
\midrule
Full \Model & \(298.24 \pm 118.99\) & \(649.70 \pm 205.28\)\\
No epistemic term & \(320.82 \pm 150.57\) & \(698.66 \pm 243.89\)\\
\bottomrule
\end{tabular}
\end{table}

\section{Conclusions}
\label{sec:conclusion}

We introduced \Model, a free-energy-based policy composition model for partially observable environments. The model extends Free-Gate~\cite{FR-EG-GR:25} by replacing state-conditioned primitive gating with belief-conditioned primitive gating. 
The resulting formulation leads to a finite-horizon
belief-space recursive algorithm, where each subproblem is convex in the primitive weights.
We validated \Model~on a partially observable key-door robotic task, with a practical receding-horizon approximation of the cost-to-go on a coarse position grid. The ablation study shows that the epistemic term improves task progress by promoting information-seeking compositions.
The hardware Robotarium experiments further demonstrate the practical applicability of \Model~on a physical robotic platform.
Future work might include learning belief-conditioned primitive libraries~\cite{JK-JP:08} and comparisons with alternative belief-space control methods~\cite{SA-JH:15}. Another future direction may be to derive a biologically
grounded neural gating dynamics for \Model, complementing the fully observed single-step 
policy-composition formulation in~\cite{FR-VC-FB-GR:25} by extending the regularized composition approach to partially observable settings.

\begin{credits}
\subsubsection{\ackname} 
We acknowledge the use of ChatGPT--5.5 for polishing the wording and grammar of the paper. All AI-assisted edits were carefully reviewed and approved by the authors.
\subsubsection{\discintname}
The authors have no competing interests to declare.
\end{credits}

\newpage
\appendix
\section{Figures}
\label{appendix_figures}

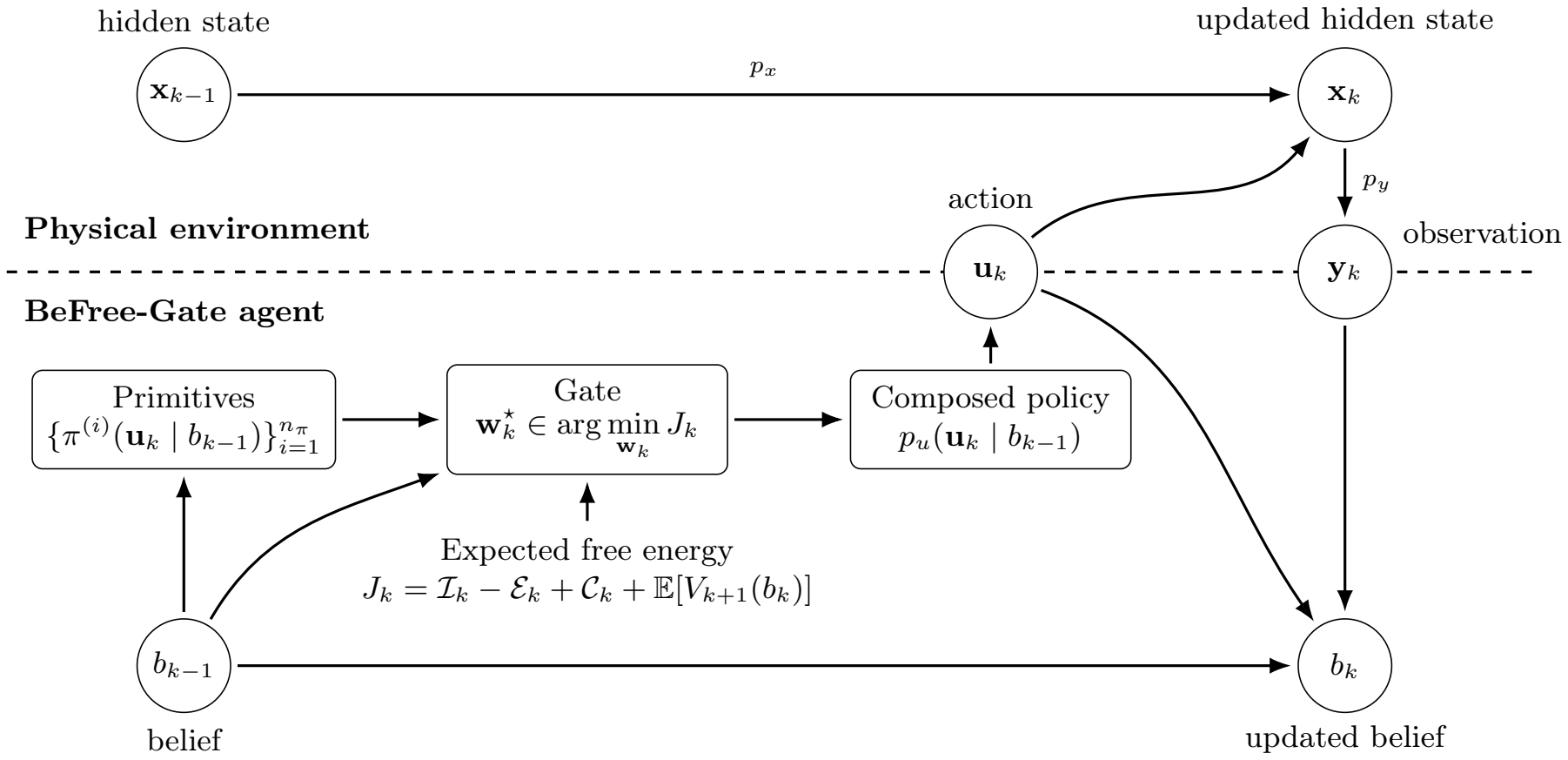
\begin{figure}[ht!]
\centering
\resizebox{0.99\textwidth}{!}{
\begin{tikzpicture}[
    x=1cm,y=1cm,
    var/.style={
        draw,
        circle,
        minimum size=0.95cm,
        align=center,
        font=\small,
        inner sep=1pt
    },
    box/.style={
        draw,
        rounded corners=3pt,
        minimum width=2.85cm,
        minimum height=1.0cm,
        align=center,
        font=\small,
        inner sep=4pt
    },
    arrow/.style={-{Latex[length=2.2mm]},thick},
    msg/.style={-{Latex[length=2.2mm]},thick,dashed},
    every node/.style={outer sep=2pt}
]

\draw[dashed,thick]
    (-1.8,2.8) -- (13.8,2.8);

\node[font=\small\bfseries,anchor=south west]
    at (-1.8,2.90) {Physical environment};

\node[font=\small\bfseries,anchor=north west]
    at (-1.8,2.70) {\Model\ agent};

\node[var] (xprev) at (0,4.6) {$\bv x_{k-1}$};
\node[var] (xk)    at (11.8,4.6) {$\bv x_k$};

\node[var,fill=white] (uk) at (8.2,2.8) {$\bv u_k$};
\node[var,fill=white] (yk) at (11.8,2.8) {$\bv y_k$};

\draw[arrow]
    (xprev) --
    node[above,font=\scriptsize] {$p_x$}
    (xk);

\draw[arrow]
    (uk) to[out=40,in=-130] (xk);

\draw[arrow]
    (xk) --
    node[right,font=\scriptsize] {$p_y$}
    (yk);

\node[var] (bprev) at (0,-1.2) {$b_{k-1}$};
\node[var] (bk)    at (11.8,-1.2) {$b_k$};

\node[box] (prims) at (0,1.3) {
    Primitives\\
    $\{\pi^{(i)}(\bv u_k\mid b_{k-1})\}_{i=1}^{\np}$
};

\node[box] (gate) at (4.1,1.3) {
    Gate\\[-0.5mm]
    $\displaystyle
    \bv w_k^\star
    \in
    \arg\min_{\bv w_k} J_k$
};

\node[box] (policy) at (8.2,1.3) {
    Composed policy\\
    $\displaystyle
    p_u(\bv u_k\mid b_{k-1})$
};

\draw[arrow]
    (bprev) -- (bk);

\draw[arrow]
    (uk) to[out=-20,in=125] (bk);

\draw[arrow]
    (yk) -- (bk);

\draw[arrow]
    (bprev) -- (prims);

\draw[arrow]
    (bprev) to[out=60,in=200] (gate);

\draw[arrow]
    (prims) -- (gate);

\draw[arrow]
    (gate) -- (policy);

\draw[arrow]
    (policy) -- (uk);

\node[font=\small,align=center] (jdef) at (4.1,-0.25) {
    Expected free energy\\
    $
    J_k
    =
    \mathcal I_k
    -
    \mathcal E_k
    +
    \mathcal C_k
    +
    \mathbb E[V_{k+1}(b_k)]
    $
};

\draw[arrow]
    (jdef.north) -- (gate.south);

\node[font=\small] at (0,5.35)
    {hidden state};

\node[font=\small] at (0,-1.95)
    {belief};

\node[font=\small] at (8.2,3.55)
    {action};

\node[font=\small] at (11.8,5.35)
    {updated hidden state};

\node[font=\small] at (13.2,3.2)
    {observation};

\node[font=\small] at (11.8,-1.95)
    {updated belief};

\end{tikzpicture}
}

\caption{
Computational-flow diagram of one step of Algorithm~\ref{alg:befree_gate_exact} for solving the \Model~problem.
The dashed line separates the physical environment from the \Model~agent.
The physical environment evolves according to $p_x(\bv x_k\mid\bv x_{k-1},\bv u_k)$ and generates observations according to $p_y(\bv y_k\mid\bv x_k)$.
The hidden state $\bv x_k$ is not directly observed; the agent receives the observation $\bv y_k$ and maintains the internal belief $b_k$ through variational filtering. The belief $b_{k-1}$ conditions the primitive library and the gating mechanism.
The gate computes the optimal composition weights by minimizing the expected-free-energy objective $J_k$, producing the composed policy $p_u(\bv u_k\mid b_{k-1})$. An action $\bv u_k$ is sampled from this policy.
After receiving the observation $\bv y_k$, the agent updates its belief according to $b_k=\tau(b_{k-1},\bv u_k,\bv y_k)$, where $\tau$ is defined by \eqref{eq:prediction_step}--\eqref{eq:correction_step} using the agent's internal transition and observation models $q_x$ and $q_y$.
}
\label{fig:flow_diagram}
\end{figure}

\section{Proofs}
\label{appendix_proofs}
\paragraph{\bf Proof of Property \ref{prop:dyn_decomp}.}
The proof follows the standard dynamic-programming decomposition for finite-horizon stochastic control problems~\cite{DPB:12}. The same backward-separation idea was used in the fully observed Free-Gate setting in~\cite{FR-EG-GR:25}; related formulations also appear in probabilistic
design; see, e.g.,~\cite{MK:96} and related references in introduction. The objective of Problem~\ref{prob:befree_gate} is
\begin{equation*}
    \E_{\rho_{1:N}}
    \left[
    \sum_{k=1}^{N}
    G_k(\bv w_k,b_{k-1})
    \right].
\end{equation*}
By conditioning on the trajectory up to time \(N-1\), as in standard dynamic-programming decompositions~\cite{DPB:12}, separating the last stage gives
\begin{align*}
&
\E_{\rho_{1:N-1}}
\left[
\sum_{k=1}^{N-1}
G_k(\bv w_k,b_{k-1})
\right]
\\
&\quad+
\E_{\rho_{1:N-1}}
\left[
\E_{\rho_N(\bv y_N,\bv u_N\mid b_{N-1})}
\left[
G_N(\bv w_N,b_{N-1})
\right]
\right].
\end{align*}
Since $G_N(\bv w_N,b_{N-1})$ is already the expected one-step free-energy objective at belief $b_{N-1}$, the inner conditional expectation reduces to $G_N(\bv w_N,b_{N-1})$.
The final-stage contribution can be treated conditionally:
for every belief $b_{N-1}$, define the terminal value $V_N(b_{N-1})$ as the optimal value of
\begin{equation*}
\begin{aligned}
\min_{\bv w_N\in\Delta^{n_\pi}}
\quad
&
G_N(\bv w_N,b_{N-1})
\\
\mathrm{s.t.}
\quad
&
p_u(\bv u_N\given b_{N-1})
=
\sum_{i=1}^{n_\pi}
w_N^{(i)}
\pi^{(i)}(\bv u_N\given b_{N-1}),
\end{aligned}
\end{equation*}
which corresponds to the recursion with terminal condition $V_{N+1}(b_N)=0$.
After optimizing this terminal subproblem for each belief $b_{N-1}$, the contribution of the final stage is given by the value function $V_N(b_{N-1})$. Thus, the original problem is reduced to an optimization over the first $N-1$ weights:
\begin{equation*}
\begin{aligned}
\min_{\{\bv w_k\}_{k=1}^{N-1}}
\quad
&
\E_{\rho_{1:N-1}}
\left[
\sum_{k=1}^{N-1}
G_k(\bv w_k,b_{k-1})
+
V_N(b_{N-1})
\right]
\\
\mathrm{s.t.}
\quad
&
p_u(\bv u_k\given b_{k-1})
=
\sum_{i=1}^{n_\pi}
w_k^{(i)}
\pi^{(i)}(\bv u_k\given b_{k-1}),
\\
&
\bv w_k\in\Delta^{n_\pi},\\
&
b_k=\tau(b_{k-1},\bv u_k,\bv y_k),
\qquad
k=1,\ldots,N-1 .
\end{aligned}
\end{equation*}

Now separate the stage $N-1$ term from the previous stages.
The reduced objective can be written as
\begin{align*}
&
\E_{\rho_{1:N-2}}
\left[
\sum_{k=1}^{N-2}
G_k(\bv w_k,b_{k-1})
\right]
\\
&\quad
+
\E_{\rho_{1:N-2}}
\left[
\E_{\rho_{N-1}(\bv y_{N-1},\bv u_{N-1}\given b_{N-2})}
\left[
G_{N-1}(\bv w_{N-1},b_{N-2})
+
V_N(b_{N-1})
\right]
\right],
\end{align*}
where $b_{N-1}=\tau(b_{N-2},\bv{u}_{N-1},\bv{y}_{N-1})$.
Thus, for a fixed belief $b_{N-2}$, the optimization over $\bv w_{N-1}$ is
\begin{equation*}
\begin{aligned}
\min_{\bv w_{N-1}\in\Delta^{n_\pi}}
\quad
&
G_{N-1}(\bv w_{N-1},b_{N-2})
\\
&+
\E_{\rho_{N-1}(\bv y_{N-1},\bv u_{N-1}\given b_{N-2})}
\left[
V_N\left(
\tau(b_{N-2},\bv u_{N-1},\bv y_{N-1})
\right)
\right]
\\
\mathrm{s.t.}
\quad
&
p_u(\bv u_{N-1}\given b_{N-2})
=
\sum_{i=1}^{n_\pi}
w_{N-1}^{(i)}
\pi^{(i)}(\bv u_{N-1}\given b_{N-2}),
\end{aligned}
\end{equation*}
whose optimal value is $V_{N-1}(b_{N-2})$.

Repeating the same argument backward yields the general recursion. At a generic time $k$, after the future stages $k+1,\ldots,N$ have been optimized, their optimal contribution is represented by $V_{k+1}(b_k)$. 
Therefore, the one-step problem at belief $b_{k-1}$ is
\begin{equation*}
\begin{aligned}
\bv w_k^\star
\in
\argmin_{\bv w_k\in\Delta^{n_\pi}}
\quad
&
G_k(\bv w_k,b_{k-1})
+
\E_{\rho_k(\bv y_k,\bv u_k\given b_{k-1})}
\left[
V_{k+1}\!\left(
\tau(b_{k-1},\bv{u}_k,\bv{y}_k)
\right)
\right]
\\
\mathrm{s.t.}
\quad
&
p_u(\bv u_k\given b_{k-1})
=
\sum_{i=1}^{n_\pi}
w_k^{(i)}
\pi^{(i)}(\bv u_k\given b_{k-1}).
\end{aligned}
\end{equation*}
The corresponding value recursion is
\begin{equation*}
\begin{aligned}
V_k(b_{k-1})
=
\min_{\bv w_k\in\Delta^{n_\pi}}
\quad
&
G_k(\bv w_k,b_{k-1})
+
\E_{\rho_k(\bv y_k,\bv u_k\given b_{k-1})}
\left[
V_{k+1}\!\left(
\tau(b_{k-1},\bv{u}_k,\bv{y}_k)
\right)
\right],
\end{aligned}
\end{equation*}
with terminal condition $V_{N+1}(b_N)=0$.

Therefore, by iterating the backward decomposition from $N$ to $1$, the
finite-horizon \Model~problem is equivalent to solving the sequence of
one-step belief-space problems stated in
Property~\ref{prop:dyn_decomp}. \hfill $\qed$

\paragraph{\bf Proof of Property \ref{prop:convexity}.}
To prove convexity of $J_k(\bv w_k,b_{k-1})$, we rely on standard convexity properties~\cite{SB-LV:04}. This provides an alternative to the Hessian-based argument used for the fully observed formulation in~\cite{FR-EG-GR:25}.

We start by considering each term of $G_k(\bv{w}_k,b_{k-1})$ defined in~\eqref{eq:one_step_efe}.
First, consider the instrumental term. By definition~\eqref{eq:instrumental_value},
\begin{align*}
    \mathcal{I}_k(\bv{w}_k,b_{k-1})
    =
    \int_{\mathcal{U}}
    \int_{\mathcal{X}}
    &
    \left(
    c_k^x(\bv{x}_k)+c_k^u(\bv{u}_k)
    \right)
    \tilde b_k(\bv{x}_k\given b_{k-1},\bv{u}_k)
    p_u(\bv{u}_k\given b_{k-1})
    d\bv{x}_k d\bv{u}_k .
\end{align*}
Substituting the composed policy $p_u(\bv{u}_k\given b_{k-1})=\sum_{i=1}^{n_\pi}w_k^{(i)}\pi^{(i)}(\bv{u}_k\given b_{k-1})$ gives
\begin{align*}
    &
    \int_{\mathcal{U}}
    \int_{\mathcal{X}}
    \left(
    c_k^x(\bv{x}_k)+c_k^u(\bv{u}_k)
    \right)
    \tilde b_k(\bv{x}_k\given b_{k-1},\bv{u}_k)
    \left(
    \sum_{i=1}^{n_\pi}
    w_k^{(i)}
    \pi^{(i)}(\bv{u}_k\given b_{k-1})
    \right)
    d\bv{x}_k d\bv{u}_k\\
    &=\sum_{i=1}^{n_\pi}
    w_k^{(i)}
    \int_{\mathcal{U}}
    \int_{\mathcal{X}}
    \left(
    c_k^x(\bv{x}_k)+c_k^u(\bv{u}_k)
    \right)
    \tilde b_k(\bv{x}_k\given b_{k-1},\bv{u}_k)
    \pi^{(i)}(\bv{u}_k\given b_{k-1})
    d\bv{x}_k d\bv{u}_k .
\end{align*}
The integral multiplying each $w_k^{(i)}$ is a scalar independent of $\bv{w}_k$. Hence $\mathcal{I}_k$ is linear, and therefore affine, in $\bv{w}_k$.

Second, consider the epistemic term. By definition~\eqref{eq:epistemic_value},
\begin{align*}
    \mathcal{E}_k(\bv{w}_k,b_{k-1})
    =
    \int_{\mathcal{U}}
    p_u(\bv{u}_k\given b_{k-1})
    \mathsf{I}
    \left(
    \bv{X}_k;\bv{Y}_k
    \given b_{k-1},\bv{U}_k=\bv{u}_k
    \right)
    d\bv{u}_k .
    \label{eq:epistemic_property_explicit}
\end{align*}
Given $b_{k-1}$, the conditional information gain $\mathsf{I}
    \left(
    \bv{X}_k;\bv{Y}_k
    \given b_{k-1},\bv{U}_k=\bv{u}_k
    \right)$
does not depend on $\bv{w}_k$.
Substituting the composed policy gives
\begin{align*}
    &\int_{\mathcal{U}}
    \left(
    \sum_{i=1}^{n_\pi}
    w_k^{(i)}
    \pi^{(i)}(\bv{u}_k\given b_{k-1})
    \right)
    \mathsf{I}
    \left(
    \bv{X}_k;\bv{Y}_k
    \given b_{k-1},\bv{U}_k=\bv{u}_k
    \right)
    d\bv{u}_k\\
    &
    =
    \sum_{i=1}^{n_\pi}
    w_k^{(i)}
    \int_{\mathcal{U}}
    \pi^{(i)}(\bv{u}_k\given b_{k-1})
    \mathsf{I}
    \left(
    \bv{X}_k;\bv{Y}_k
    \given b_{k-1},\bv{U}_k=\bv{u}_k
    \right)
    d\bv{u}_k .
\end{align*}
Again, the integral multiplying each $w_k^{(i)}$ is independent of $\bv{w}_k$. Thus $\mathcal{E}_k$ is linear in $\bv{w}_k$, and $-\mathcal{E}_k$ is also affine in $\bv{w}_k$.

Third, the policy-complexity term defined in~\eqref{eq:policy_complexity} is
\[
    \mathcal{C}_k(\bv w_k,b_{k-1})
    :=
    \DKL{
    p_u(\cdot\given b_{k-1})
    }{
    q_u(\cdot\given b_{k-1})
    }
\]
The KL divergence is convex in its first argument. Since the composed policy \(p_u(\cdot\mid b_{k-1})\) depends affinely on \(\bv w_k\), the
policy-complexity term is convex in \(\bv{w}_k\)~\cite{SB-LV:04}.

Finally, consider the future belief-value term of $J_k(\bv{w}_k,b_{k-1})$
\begin{align*}
    &
    \E_{\rho_k(\bv{y}_k,\bv{u}_k\given b_{k-1})}
    \left[
    V_{k+1}\!\left(
    \tau(b_{k-1},\bv{u}_k,\bv{y}_k)\right)
    \right]
    \\
    &=
    \int_{\mathcal{U}}
    \int_{\mathcal{Y}}
    V_{k+1}\!\left(
    \tau(b_{k-1},\bv{u}_k,\bv{y}_k)\right)
    \rho_k(\bv{y}_k\given b_{k-1},\bv{u}_k)
    p_u(\bv{u}_k\given b_{k-1})
    d\bv{y}_k d\bv{u}_k .
\end{align*}
Substituting the composed policy gives
\begin{align*}
    &
    \int_{\mathcal{U}}
    \int_{\mathcal{Y}}
    V_{k+1}\!\left(
    \tau(b_{k-1},\bv{u}_k,\bv{y}_k)\right)
    \rho_k(\bv{y}_k\given b_{k-1},\bv{u}_k)
    \left(
    \sum_{i=1}^{n_\pi}
    w_k^{(i)}
    \pi^{(i)}(\bv{u}_k\given b_{k-1})
    \right)
    d\bv{y}_k d\bv{u}_k\\
    &=
    \sum_{i=1}^{n_\pi}
    w_k^{(i)}
    \int_{\mathcal{U}}
    \int_{\mathcal{Y}}
    V_{k+1}\!\left(
    \tau(b_{k-1},\bv{u}_k,\bv{y}_k)\right)
    \rho_k(\bv{y}_k\given b_{k-1},\bv{u}_k)
    \pi^{(i)}(\bv{u}_k\given b_{k-1})
    d\bv{y}_k d\bv{u}_k .
\end{align*}
The double integral multiplying each weight is independent of $\bv{w}_k$. Hence the future belief-value term is linear, and therefore
affine, in $\bv{w}_k$.

Combining the terms, $J_k$ is the sum of affine terms and one convex term. Therefore $J_k(\cdot,b_{k-1})$ is convex on $\Delta^{n_\pi}$.

Finally, to prove strict convexity, note that 
the KL divergence is strictly convex in its first argument. Since strict convexity is preserved under precomposition with an injective affine map, it remains to show that the map \(\bv w_k\mapsto p_u(\cdot\mid b_{k-1})\) is injective.
Assumption~\ref{ass:affine_independence} gives this injectivity because two different weight vectors cannot induce the same composed policy. 
Indeed, if two weight vectors $\bv w_k\neq \tilde{\bv{w}}_k$ induced the same composed policy, then
$
\sum_{i=1}^{n_\pi}
(w_k^{(i)}-\tilde{w}_k^{(i)})
\pi^{(i)}(\bv u_k\mid b_{k-1})=0
$
for almost every $\bv{u}_k\in\mathcal U$. Moreover, since both weight vectors belong to the simplex,
$\sum_{i=1}^{n_\pi}(w_k^{(i)}-\tilde w_k^{(i)})=0$. By Assumption~\ref{ass:affine_independence},
all coefficients are zero, contradicting
$\bv w_k\neq \tilde{\bv{w}}_k$. Hence the affine map from weights to composed policies is injective and the policy-complexity term is strictly
convex in $\bv{w}_k$. Since all other terms in $J_k$ are affine, $J_k(\cdot,b_{k-1})$ is strictly convex on $\Delta^{n_\pi}$. 

\hfill $\qed$

\newpage
\bibliographystyle{splncs04}

\bibliography{bibliography_arxiv}

@article{friston2010,
  author  = {Friston, Karl},
  title   = {The Free-Energy Principle: A Unified Brain Theory?},
  journal = {Nature Reviews Neuroscience},
  volume  = {11},
  number  = {2},
  pages   = {127--138},
  year    = {2010},
  doi     = {10.1038/nrn2787}
}

@article{ET:09,
  title =	 {Efficient computation of optimal actions},
  volume =	 106,
  DOI =		 {10.1073/pnas.0710743106},
  number =	 28,
  journal =	 {{Proc. Natl. Acad. Sci. U.S.A.}},
  author =	 {E. Todorov},
  year =	 2009,
  pages =	 {11478-11483}
}

@article{BK_VG_MO:13,
  title = {Optimal Control as a Graphical Model Inference Problem},
  volume = {23},
  ISSN = {2334-0835},
  DOI = {10.1609/icaps.v23i1.13573},
  journal = {Proceedings of the International Conference on Automated Planning and Scheduling},
  publisher = {Association for the Advancement of Artificial Intelligence (AAAI)},
  author = {Kappen,  Hilbert and Gomez,  Vicen\c{c} and Opper,  Manfred},
  year = {2013},
  pages = {472–473}
}

@inproceedings{ET_ET:12,
  title = {Relative entropy and free energy dualities: Connections to Path Integral and KL control},
  url = {http://dx.doi.org/10.1109/CDC.2012.6426381},
  DOI = {10.1109/cdc.2012.6426381},
  booktitle = {2012 IEEE 51st IEEE Conference on Decision and Control (CDC)},
  publisher = {IEEE},
  author = {Theodorou,  Evangelos A. and Todorov,  Emanuel},
  year = {2012},
  month = Dec,
  pages = {1466–1473}
}

@book{parr2022,
  author    = {Parr, Thomas and Pezzulo, Giovanni and Friston, Karl J.},
  title     = {Active Inference: The Free Energy Principle in Mind, Brain, and Behavior},
  publisher = {MIT Press},
  year      = {2022},
  doi       = {10.7551/mitpress/12441.001.0001}
}

@article{pezzulo2018,
  author  = {Pezzulo, Giovanni and Rigoli, Francesco and Friston, Karl J.},
  title   = {Hierarchical Active Inference: A Theory of Motivated Control},
  journal = {Trends in Cognitive Sciences},
  volume  = {22},
  number  = {4},
  pages   = {294--306},
  year    = {2018},
  doi     = {10.1016/j.tics.2018.01.009}
}

@article{paul2024,
  author  = {Paul, Arnauld and Isomura, Takuya and Razi, Adeel},
  title   = {On Predictive Planning and Counterfactual Learning in Active Inference},
  journal = {Entropy},
  volume  = {26},
  number  = {6},
  pages   = {484},
  year    = {2024},
  doi     = {10.3390/e26060484}
}

@article{DG-GR:22,
  title = {On a probabilistic approach to synthesize control policies from example datasets},
  volume = {137},
  ISSN = {0005-1098},
  url = {http://dx.doi.org/10.1016/j.automatica.2021.110121},
  DOI = {10.1016/j.automatica.2021.110121},
  journal = {Automatica},
  publisher = {Elsevier BV},
  author = {Gagliardi,  Davide and Russo,  Giovanni},
  year = {2022},
  month = mar,
  pages = {110121}
}

@article{garrabe2023,
  author  = {Garrab{\'e}, {\'E}miland and Lamberti, Mattia and Russo, Giovanni},
  title   = {Optimal Decision-Making for Autonomous Agents via Data Composition},
  journal = {IEEE Control Systems Letters},
  volume  = {7},
  pages   = {2557--2562},
  year    = {2023},
  doi     = {10.1109/LCSYS.2023.3285427}
}

@article{garrabe2025,
  author  = {Garrab{\'e}, {\'E}miland and Jesawada, Hrushikesh and Del Vecchio, Carlo and Russo, Giovanni},
  title   = {On Convex Data-Driven Inverse Optimal Control for Nonlinear, Non-Stationary and Stochastic Systems},
  journal = {Automatica},
  volume  = {173},
  pages   = {112015},
  year    = {2025},
  doi     = {10.1016/j.automatica.2024.112015}
}

@book{sutton1998,
  author    = {Sutton, Richard S. and Barto, Andrew G.},
  title     = {Reinforcement Learning: An Introduction},
  publisher = {MIT Press},
  address   = {Cambridge, MA},
  year      = {1998}
}

@article{kaelbling1998,
  author  = {Kaelbling, Leslie Pack and Littman, Michael L. and Cassandra, Anthony R.},
  title   = {Planning and Acting in Partially Observable Stochastic Domains},
  journal = {Artificial Intelligence},
  volume  = {101},
  number  = {1--2},
  pages   = {99--134},
  year    = {1998},
  doi     = {10.1016/S0004-3702(98)00023-X}
}

@book{thrun2005,
  author    = {Thrun, Sebastian and Burgard, Wolfram and Fox, Dieter},
  title     = {Probabilistic Robotics},
  publisher = {MIT Press},
  address   = {Cambridge, MA},
  year      = {2005}
}

@article{mazzaglia2022deep,
  author  = {Mazzaglia, Pietro and Verbelen, Tim and {\c{C}}atal, Ozan and Dhoedt, Bart},
  title   = {The Free Energy Principle for Perception and Action: A Deep Learning Perspective},
  journal = {Entropy},
  volume  = {24},
  number  = {2},
  pages   = {301},
  year    = {2022},
  doi     = {10.3390/e24020301}
}

@article{champion2026reframing,
  author  = {Champion, Th{\'e}ophile and Bowman, Howard and Markovi{\'c}, Dimitrije and Grze{\'s}, Marek},
  title   = {Reframing the Expected Free Energy: Four Formulations and a Unification},
  journal = {Neural Computation},
  volume  = {38},
  number  = {3},
  pages   = {439--469},
  year    = {2026},
  doi     = {10.1162/NECO.a.1491}
}

@article{FW:45,
  author  = {F. Wilcoxon},
  title   = {{Individual Comparisons by Ranking Methods}},
  journal = {{Biometrics Bulletin}},
  volume  = {1},
  number  = {6},
  pages   = {80--83},
  year    = {1945},
  doi     = {10.2307/3001968}
}

@ARTICLE{RAJ-MIJ-SJN-GEH:91,
  author={R. A. Jacobs and M. I. Jordan and S. J. Nowlan and G. E. Hinton},
  journal={{Neural Computation}}, 
  title={{Adaptive Mixtures of Local Experts}}, 
  year={1991},
  volume={3},
  number={1},
  pages={79-87},
  doi={10.1162/neco.1991.3.1.79}}

@article{MK:96,
title = {Towards fully probabilistic control design},
journal = {Automatica},
volume = {32},
number = {12},
pages = {1719-1722},
year = {1996},
issn = {0005-1098},
doi = {https://doi.org/10.1016/S0005-1098(96)80009-4},
author = {M. Kárný}
}

@article{DMW-MK:98,
title = {Multiple paired forward and inverse models for motor control},
journal = {{Neural Networks}},
volume = {11},
number = {7},
pages = {1317-1329},
year = {1998},
issn = {0893-6080},
doi = {https://doi.org/10.1016/S0893-6080(98)00066-5},
author = {D.M. Wolpert and M. Kawato}
}

@article{RSS-DP-SS:99,
title = {{Between MDPs and semi-MDPs: A framework for temporal abstraction in reinforcement learning}},
journal = {{Artificial Intelligence}},
volume = {112},
number = {1},
pages = {181-211},
year = {1999},
issn = {0004-3702},
doi = {10.1016/S0004-3702(99)00052-1},
author = {R. S. Sutton and D. Precup and S. Singh}
}

@book{SB-LV:04,
  author    = {S. Boyd and L. Vandenberghe},
  title     = {{Convex Optimization}},
  publisher = {Cambridge University Press},
  year      = {2004}
}

@inproceedings{JK-JP:08,
 author = {J. Kober and J. Peters},
 booktitle = {Advances in Neural Information Processing Systems},
 editor = {D. Koller and D. Schuurmans and Y. Bengio and L. Bottou},
 pages = {},
 publisher = {Curran Associates, Inc.},
 title = {{Policy Search for Motor Primitives in Robotics}},
 volume = {21},
 year = {2008}
}

@book{DPB:12,
  author    = {D. P. Bertsekas},
  title     = {{Dynamic Programming and Optimal Control}},
  volume    = {1},
  edition   = {4},
  publisher = {Athena Scientific},
  year      = {2012}
}

@article{KF-FR-DO-CM-TF-GP:15,
author = {K. Friston and F. Rigoli and D. Ognibene and C. Mathys and T. Fitzgerald and G. Pezzulo},
title = {Active inference and epistemic value},
journal = {Cognitive Neuroscience},
volume = {6},
number = {4},
pages = {187--214},
year = {2015},
publisher = {Routledge},
doi = {10.1080/17588928.2015.1020053}
}

@inproceedings{SA-JH:15,
  author    = {S. Omidshafiei and A.A. Agha-mohammadi and C. Amato and J. P. How},
  title     = {{Decentralized control of Partially Observable Markov Decision Processes using belief space macro-actions}},
  booktitle = {2015 IEEE International Conference on Robotics and Automation (ICRA)},
  pages     = {5962--5969},
  year      = {2015},
  doi={10.1109/ICRA.2015.7140035}
  }

@article{SD-SB:16,
  author  = {S. Diamond and S. Boyd},
  title   = {{CVXPY: A Python-Embedded Modeling Language for Convex Optimization}},
  journal = {Journal of Machine Learning Research},
  volume  = {17},
  number  = {83},
  pages   = {1--5},
  year    = {2016}
}

@article{KF-TF-FR-PS-GP:17,
    author = {K. Friston and T. FitzGerald and F. Rigoli and P. Schwartenbeck and G. Pezzulo},
    title = {{Active Inference: A Process Theory}},
    journal = {Neural Computation},
    volume = {29},
    number = {1},
    pages = {1-49},
    year = {2017},
    month = {01},
    issn = {0899-7667},
    doi = {10.1162/NECO_a_00912}
}

@INPROCEEDINGS{PL-GC:18,
  author={P. Lanillos and G. Cheng},
  booktitle={{2018 IEEE/RSJ International Conference on Intelligent Robots and Systems (IROS)}}, 
  title={{Adaptive Robot Body Learning and Estimation Through Predictive Coding}}, 
  year={2018},
  volume={},
  number={},
  pages={4083-4090},
  doi={10.1109/IROS.2018.8593684}}

@article{AP-CD-JP-GN:18,
  title={Using probabilistic movement primitives in robotics},
  author={A. Paraschos and C. Daniel and J. Peters and G. Neumann},
  journal={{Autonomous Robots}},
  volume={42},
  number={3},
  pages={529--551},
  year={2018},
  publisher={Springer},
  doi={10.1007/s10514-017-9648-7}
}

@article{LDC-TP-NS-SV-VN-KF:20,
title = {Active inference on discrete state-spaces: {A} synthesis},
journal = {Journal of Mathematical Psychology},
volume = {99},
pages = {102447},
year = {2020},
issn = {0022-2496},
doi = {10.1016/j.jmp.2020.102447},
author = {L. {Da Costa} and T. Parr and N. Sajid and S. Veselic and V. Neacsu and K. Friston}
}

@ARTICLE{CP-RF-CHC:20,
  author={C. Pezzato and R. Ferrari and C. H. Corbato},
  journal={IEEE Robotics and Automation Letters}, 
  title={A Novel Adaptive Controller for Robot Manipulators Based on Active Inference}, 
  year={2020},
  volume={5},
  number={2},
  pages={2973-2980},
  doi={10.1109/LRA.2020.2974451}}

@ARTICLE{SW-PG-LW-SM-GN-MM-ME:20,
  author={S. Wilson and P. Glotfelter and L. Wang and S. Mayya and G. Notomista and M. Mote and M. Egerstedt},
  journal={IEEE Control Systems Magazine}, 
  title={{The Robotarium: Globally Impactful Opportunities, Challenges, and Lessons Learned in Remote-Access, Distributed Control of Multirobot Systems}}, 
  year={2020},
  volume={40},
  number={1},
  pages={26-44},
  doi={10.1109/MCS.2019.2949973}
}

@article{SP-BS-AT-CQ:21,
author = {S. Pateria and B. Subagdja and A. Tan and C. Quek},
title = {{Hierarchical Reinforcement Learning: A Comprehensive Survey}}, 
year = {2021},
issue_date = {June 2022},
publisher = {{Association for Computing Machinery}},
address = {New York, NY, USA},
volume = {54}, 
number = {5},
issn = {0360-0300},
doi = {10.1145/3453160}
}

@article{PL-CM-CP-AAM-MB-WO-AT-BM-MW-CB-JT:21,
  author  = {P. Lanillos and C. Meo and C. Pezzato and A. A. Meera and M. Baioumy and W. Ohata and A. Tschantz and B. Millidge and M. Wisse and C. L. Buckley and J. Tani},
  title   = {{Active Inference in Robotics and Artificial Agents: Survey and Challenges}},
  journal = {arXiv preprint arXiv:2112.01871},
  year    = {2021},
  doi     = {10.48550/arXiv.2112.01871}
}

@Article{LDC-PL-NS-KF-SK:22,
AUTHOR = {L. Da Costa and P. Lanillos and N. Sajid and K. Friston and S. Khan},
TITLE = {{How Active Inference Could Help Revolutionise Robotics}},
JOURNAL = {Entropy},
VOLUME = {24},
YEAR = {2022},
NUMBER = {3},
ARTICLE-NUMBER = {361},
PubMedID = {35327872},
ISSN = {1099-4300},
DOI = {10.3390/e24030361}
}

@article{TJP-SPW:23,
author = {T. J. Prescott  and S. P. Wilson},
title = {Understanding brain functional architecture through robotics},
journal = {Science Robotics},
volume = {8},
number = {78},
pages = {eadg6014},
year = {2023},
doi = {10.1126/scirobotics.adg6014}}

@InProceedings{FR-EG-GR:25,
author={F. Rossi
and {\'E}. Garrab{\'e}
and G. Russo},
editor={M. Albarracin
and others},
title={{Free-Gate: Planning, Control and Policy Composition via Free Energy Gating}},
booktitle={{Active Inference}},
year="2026",
publisher={{Springer Nature Switzerland}},
address={Cham},
pages={348--363},
isbn={978-3-032-16955-6},
doi={10.1007/978-3-032-16955-6_20}
}

@InProceedings{WWLN-ML-TVDL-BDV:26,
author="W. W. L. Nuijten
and M. Lukashchuk
and T. van de Laar
and B. de Vries",
editor="Albarracin, Mahault
and others",
title={{A Message Passing Realization of Expected Free Energy Minimization}},
booktitle="Active Inference",
year="2026",
publisher="Springer Nature Switzerland",
address="Cham",
pages="75--98",
isbn="978-3-032-16955-6",
doi={10.1007/978-3-032-16955-6_5}
}

@article{FR-VC-FB-GR:25,
  title={{An Energy-Based Mechanism for Compositional Behavior}},
  author={F. Rossi and V. Centorrino and F. Bullo and G. Russo},
  journal={arXiv preprint arXiv:2512.04745},
  year={2025}
}

@article{AS-HJ-KF-GR:26,
  author  = {A. Shafiei and H. Jesawada and K. Friston and G. Russo},
  title   = {Distributionally robust free energy principle for decision-making},
  journal = {{Nature Communications}},
  volume  = {17},
  number  = {1},
  pages   = {707},
  year    = {2026},
  doi     = {10.1038/s41467-025-67348-6}
}

@article{HJ-GR-AS-FAD:26,
  title={{Learning-Based Robust Control: Unifying Exploration and Distributional Robustness for Reliable Robotics via Free Energy}},
  author={H. Jesawada and G. Russo and A. Swikir and F. Abu-Dakka},
  journal={arXiv preprint arXiv:2603.06831},
  year={2026},
  doi={10.48550/arXiv.2603.06831}
}
\end{document}